\documentclass[11pt,reqno]{amsart}

\usepackage[T1]{fontenc}
\usepackage{lmodern,amssymb,mathtools,microtype}
\usepackage[letterpaper,textwidth=5.88in,textheight=9in,centering]{geometry}
\usepackage{tikz}
\usepackage[colorlinks=true,linkcolor=blue!45!black,
  citecolor=blue!45!black,urlcolor=blue!45!black]{hyperref}
\hypersetup{pdftitle={Type II Singularities in Embedded Space Curve Shortening},pdfauthor={Qi Sun}}

\newtheorem{theorem}{Theorem}[section]
\newtheorem{lemma}[theorem]{Lemma}
\theoremstyle{definition}
\newtheorem{definition}[theorem]{Definition}
\numberwithin{equation}{section}

\newcommand{\R}{\mathbb R}
\newcommand{\eps}{\varepsilon}
\newcommand{\Ptot}{\mathcal P}
\newcommand{\Sone}{S^1}

\title[Type II Singularities in Embedded Space Curve Shortening]{Type II Singularities in Embedded Space Curve Shortening}
\author{Qi Sun}
\address{Department of Mathematics, Rutgers University, Piscataway, NJ 08854, USA}
\email{qs176@math.rutgers.edu}
\date{\today}

\begin{document}

\begin{abstract}
We show that there exists a smooth closed curve in $\mathbb R^3$ which
remains embedded under curve shortening flow, shrinks to a point, yet
develops a Type II singularity. The total curvature of the initial curve can be chosen to be
arbitrarily close to $2\pi$. This disproves a folklore conjecture.
\end{abstract}

\maketitle
\section{Introduction}\label{sec:intro}

Let us consider the curve shortening flow (CSF)
\begin{equation}\label{eq:csf}
 \gamma_t=\gamma_{ss},\qquad \gamma(u,0)=\gamma_0(u),
\end{equation}
where $\gamma:\Sone\times[0,T)\to\R^3$ is a smooth family of closed immersed
curves, $\Sone=\R/(2\pi\mathbb Z)$ and
$\partial_s=|\gamma_u|^{-1}\partial_u$ is the derivative with respect to
arclength. Here $T$ is the first singular time. We say that the singularity
is of Type~I if
\[
 \limsup_{t\uparrow T}\,(T-t)\max_{u\in\Sone} k^2(u,t)<\infty,
\]
and of Type~II otherwise, where curvature $k=|\gamma_{ss}|$.

The well-known Gage--Hamilton--Grayson theorem~\cite{GH,Gray87} says that
every smooth closed embedded planar curve shrinks to a round point
under CSF. In particular, the singularity is of Type~I. In \cite{sun2024curve,sun2025huisken,sun2025singularities}, the author shows that any smooth closed immersed curve in $\R^n$ with a one-to-one convex
projection onto a 2-plane develops a Type~I singularity and shrinks to a round point under CSF. See also \cite{Litzinger,Corrales,Khan24}.

To the best of the author's knowledge, in all previously known examples of Type~II singularities in CSF, the evolving curve has self-intersections; see \cite{Gray,Ang91,AV,BS}. It has been unclear whether there are other mechanisms of formation of Type~II singularities. Particularly, in \cite[Conjecture~1.3]{Khan}, Khan recorded the folklore conjecture that if the initial curve $\gamma_0$ is embedded, then the singularity is of Type~I. 

In general, an initially embedded space curve may evolve to have self-intersections under CSF before the first singular time, as pointed out by Altschuler \cite{Alt}. One may further ask the following question.

\smallskip
\noindent
\emph{Suppose $\gamma(\cdot,t)$ is embedded for every $t\in[0,T)$
and shrinks to a point as $t\uparrow T$. Is the singularity of Type~I?}
\smallskip

In this paper, we give a negative answer to the question and to the conjecture \cite[Conjecture~1.3]{Khan}. Furthermore, the initial total curvature
$\Ptot(\gamma_0)=\int_{\gamma_0} k\,ds$ can be arbitrarily close to $2\pi$,
see subsection~\ref{subsec:total-curvature}.

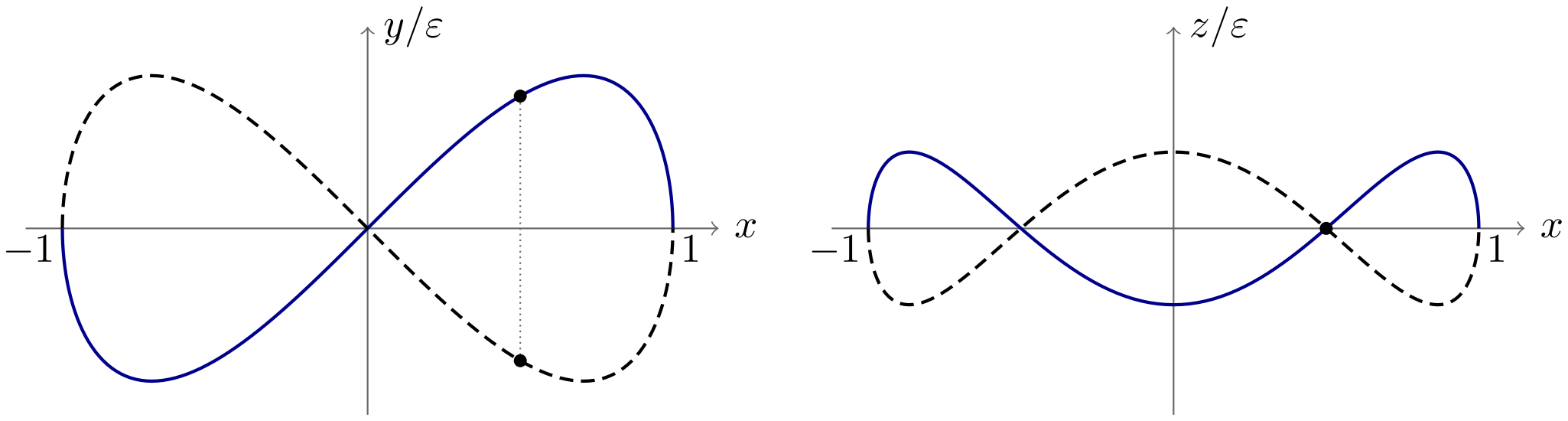
\begin{figure}[!htbp]
\centering
\begin{tikzpicture}[x=2.64cm,y=2.64cm,font=\small,
  axis/.style={->,thin,black!60},first/.style={thick,blue!55!black},
  second/.style={thick,black,dash pattern=on 3.4pt off 1.9pt}]
  \foreach \shift/\height in {0/y,2.64/z}{
    \begin{scope}[shift={(\shift,0)}]
      \draw[axis] (-1.12,0)--(1.15,0) node[right,black] {$x$};
      \draw[axis] (0,-.61)--(0,.66) node[right,black] {$\height/\eps$};
      \node[below left,inner sep=1.7pt] at (-1,0) {$-1$};
      \node[below right,inner sep=1.7pt] at (1,0) {$1$};
    \end{scope}
  }
  \draw[black!60,densely dotted] (.5,-.433013)--(.5,.433013);
  \foreach \lo/\hi/\style in {0/180/first,180/360/second}{
    \draw[\style] plot[domain=\lo:\hi,samples=121,variable=\a]
      ({cos(\a)},{sin(\a)*cos(\a)});
    \draw[\style] plot[domain=\lo:\hi,samples=121,variable=\a]
      ({2.64+cos(\a)},{sin(\a)*(cos(\a)^2-.25)});
  }
  \fill (.5,.433013) circle (1.6pt) (.5,-.433013) circle (1.6pt)
     (3.14,0) circle (1.6pt);
\end{tikzpicture}
\caption{Illustration of projections of $X_{\eps,b}$ when $b=1/4$.}
\label{fig:projections}
\end{figure}

For $\eps>0$ and $0\le b\le1$, we consider the curves
\begin{equation}\label{eq:family}
 X_{\eps,b}(u)
   =\bigl(\cos u,\,\eps\sin u\cos u,\,\eps\sin u\,(\cos^2u-b)\bigr).
\end{equation}
See Figure~\ref{fig:projections}.

Our main result is the following.

\begin{theorem}\label{thm:main}
For every $\eps>0$ there exists $b_*\in(0,1)$ such that the CSF
starting from $X_{\eps,b_*}$ remains embedded for $0\le t<T$,
shrinks to the origin and develops a Type~II singularity as $t\uparrow T$.
\end{theorem}

The $xy$-projection of $X_{\eps,b}$ is a symmetric figure-eight curve
(see also \cite{Gray,angenent2026no}). After rescaling the $z$-coordinate by $1/\eps$,
the $xz$-projection is precisely the family of curves considered by
Angenent et al.~\cite[\S5.3]{Loops}, with $\lambda=\sqrt{b}$.
Our choice of the parameter $b$ in subsection~3.1 is related to
their construction of a vanishing three-loop.

\section{Point extinction}\label{sec:ext}

The goal of this section is to prove the CSF starting from $X_{\eps,b}$ shrinks to a point.

More generally, for $c>0$ and an even function $g\in C^\infty([-1,1])$, we consider the immersed curves
\begin{equation}\label{eq:general}
Y_{c,g}(u)=\bigl(\cos u,\,c\sin u\cos u,\,\sin u\,g(\cos u)\bigr).
\end{equation}
In particular, $X_{\eps,b}=Y_{\eps,g}$ when $g(x)=\eps(x^2-b)$.

We will establish the following theorem in this section.
\begin{theorem}\label{thm:ext}
For any $c>0$ and any even function $g$, the CSF starting with $Y_{c,g}$ shrinks to the origin.
\end{theorem}

Throughout the rest of this section, we denote by $\gamma=(x,y,z)$ the solution to \eqref{eq:csf} starting from $\gamma_0 = Y_{c,g}$.

Set
\[
 x_{\max}(t):=\max_{\Sone}x(\cdot,t).
\]
To prove Theorem~\ref{thm:ext}, it suffices to show that $x_{\max}(t)$ tends
to zero as $t$ approaches $T$ due to the following lemma.

\begin{lemma}[Width estimate]\label{lem:width}
There exists $C>0$ depending only on the initial curve such that
\begin{equation}\label{eq:width}
 y^2+z^2\le C\bigl(x_{\max}(t)-|x|\bigr)
 \qquad\text{on }\Sone\times[0,T).
\end{equation}
\end{lemma}

\subsection{Preliminaries}
By uniqueness of solutions, the symmetries of the initial curve are preserved under CSF.

\begin{definition}[Tips and midpoints]\label{def:tips-midpoints}
We call $\gamma(0,t)$ and $\gamma(\pi,t)$ the two \emph{tips}, and
$\gamma(\pi/2,t)$ and $\gamma(3\pi/2,t)$ the two \emph{midpoints}.
\end{definition}

By symmetry, the tips lie on the $x$-axis and the midpoints lie on the $z$-axis. 

By the Sturmian theorem \cite{Ang}, we have the following lemma.

\begin{lemma}[Graphs over the $x$-axis]\label{lem:xgraphs}
For $0\le t<T$, we have
\begin{equation}\label{eq:signs}
 x_s<0\quad\text{on }0<u<\pi,\qquad
 y>0\quad\text{on }0<u<\pi/2,
\end{equation}
and $x_{\max}(t)=x(0,t)$ is positive and strictly decreasing.
\end{lemma}

\subsection{Width estimate}
We next estimate the distance to the $x$-axis in terms of
$x_{\max}(t)-|x|$.

\begin{proof}[Proof of Lemma~\ref{lem:width}]
Let $w=(y,z)$. We compare $|w|$ with $-x_s$ on $0\le u\le\pi$.

\smallskip
\noindent\emph{Step 1. Initial comparison.}
By \eqref{eq:general},
\[
 |w(u,0)|\le(\|g\|_\infty+c)\sin u,\qquad
 -x_s(u,0)=\frac{\sin u}{|\gamma_{0,u}|}
 \ge\frac{\sin u}{\|\gamma_{0,u}\|_\infty}.
\]
Thus $-x_s\ge d|w|$ initially if we take
$d=\bigl((\|g\|_\infty+c)\|\gamma_{0,u}\|_\infty\bigr)^{-1}>0$.

\smallskip
\noindent\emph{Step 2. Preservation by the maximum principle.}
Fix a unit vector $a\in\R^2$. Since $\langle a,w\rangle\le |w|$, Step~1 gives
$-x_s-d\langle a,w\rangle\ge0$ initially. This function vanishes at both
tips since $x_s=0$ and $w=0$ there by symmetry.
By \eqref{eq:csf} and \cite[Lemma~2.1]{sun2024curve},
\[
 (\partial_t-\partial_{ss})(-x_s-d\langle a,w\rangle)=-k^2x_s\ge0,
\]
where we used $x_s<0$ on $0<u<\pi$ by \eqref{eq:signs}. Since $\gamma$ is a smooth
immersion, the operator is uniformly parabolic on each compact time interval
in $[0,T)$. The maximum principle therefore gives
$-x_s\ge d\langle a,w\rangle$ for $0\le t<T$. Taking the supremum over
all unit vectors $a$, we obtain $-x_s\ge d|w|$.

\smallskip
\noindent\emph{Step 3. Integration from both tips.}
Since $s$ is arclength, $x_s^2+|w_s|^2=|\gamma_s|^2=1$. Hence $|w_s|\le1$,
and Step~2 gives
\[
 \big|(|w|^2)_s\big|\le 2|w||w_s|\le 2|w|\le-\frac2d x_s.
\]
Integrating from the right and left tips, where $w=0$, gives, respectively,
\[
 |w|^2\le\frac2d\bigl(x(0,t)-x\bigr),\qquad
 |w|^2\le\frac2d\bigl(x-x(\pi,t)\bigr).
\]
By Lemma~\ref{lem:xgraphs} and symmetry, $x(0,t)=-x(\pi,t)=x_{\max}(t)$.
Taking the smaller of the two bounds gives \eqref{eq:width} with $C=2/d$.
Since $x$ and $|w|$ are unchanged under $u\mapsto -u$, the estimate holds
on the other half as well.
\end{proof}

\subsection{Proof of Theorem~\ref{thm:ext}}
By Lemma~\ref{lem:xgraphs},
\[
 x_T:=\lim_{t\uparrow T}x_{\max}(t)
\]
exists
and is nonnegative. As pointed out at the start of Section~\ref{sec:ext},
to prove Theorem~\ref{thm:ext} we only need to prove $x_T = 0$.
Suppose otherwise, $x_T$ is positive. We will bound the curvature
using $x$ as a coordinate away from the tips and $y$ near the tips.

\begin{lemma}[Interior estimates]\label{lem:graph}
Suppose that $x_T>0$.
\begin{enumerate}
 \item[\textup{(a)}] There exists $m>0$ such that
 \[
  y_{\max}(t):=\max_{\Sone}y(\cdot,t)\ge m\qquad\text{for }0\le t<T.
 \]
 \item[\textup{(b)}] Let $\xi=x$ or $y$. Suppose that for some $R>0$,
 \[
  \xi_s\ne0\qquad\text{whenever }|\xi|<R,\quad 0\le t<T.
 \]
 Then for each $0<r<R$ there exists $C_r>0$ such that
 \[
  k\le C_r\qquad\text{whenever }|\xi|\le r,\quad 0\le t<T.
 \]
\end{enumerate}
\end{lemma}

\begin{proof}
For $\xi=x$ or $y$ and $a<b$, set
\[
 \lambda=\frac{\pi}{b-a},\qquad
 \phi=e^{-\lambda^2t}\sin\bigl(\lambda(\xi-a)\bigr).
\]
Since $\xi_t=\xi_{ss}$ and $|\xi_s|\le1$, on $a\le\xi\le b$ we have
\[
 (\partial_t-\partial_{ss})\phi=\lambda^2(\xi_s^2-1)\phi\le0.
\]

\noindent\textup{(a)} Take $\xi=x$ and $[a,b]=[x_T/4,3x_T/4]$.
On the first quarter, $x$ decreases from $x_{\max}(t)\ge x_T$ to zero.
Thus the arc over $[a,b]$ lies in $0<u<\pi/2$, where $y>0$ by \eqref{eq:signs}.
Let $\delta>0$ be the minimum of $y$ on this arc at $t=0$.
Then $y\ge\delta\phi$ initially since $\phi\le1$, and at both moving endpoints
since $\phi=0$. As $y_t=y_{ss}$, the maximum principle gives $y\ge\delta\phi$
throughout the arc. At $x=x_T/2$ we obtain
\[
 y_{\max}(t)\ge y\ge\delta e^{-\lambda^2T}=:m>0,
\]
since $T<\infty$ by \cite[Corollary~6.3]{sun2024curve}.

\smallskip
\noindent\textup{(b)} Fix $0<r<R$ and choose $r<R'<R$. Take $[a,b]=[-R',R']$.
Since $\xi_s\ne0$ on $|\xi|\le R'$, each component of this set is a graph
over $[-R',R']$. These finitely many graphs vary smoothly with $t$ by
the implicit function theorem. On each graph, \cite[Lemma~2.1]{sun2024curve} gives
\[
 (\partial_t-\partial_{ss})|\xi_s|=k^2|\xi_s|\ge0.
\]
The same comparison gives $|\xi_s|\ge\delta\phi$, where $\delta>0$ is now
the minimum of $|\xi_s|$ on $|\xi|\le R'$ at $t=0$. Thus
$|\partial_\xi\gamma|=1/|\xi_s|$ is uniformly bounded on $|\xi|\le(r+R')/2$.
Applying \cite[Proposition~6.5]{sun2024curve} to each graph gives a uniform
curvature bound on $|\xi|\le r$.
\end{proof}

Now we continue the proof to contradict $x_T>0$.

\smallskip
\noindent\emph{Step 1. Curvature away from the tips.}
By Lemma~\ref{lem:xgraphs} and symmetry, $x_s\ne0$ wherever $|x|<x_T$,
since $x_{\max}(t)\ge x_T$. Lemma~\ref{lem:graph}(b) with $\xi=x$ and
$R=x_T$ gives a uniform curvature bound on $|x|\le r$ for each $0<r<x_T$.

\smallskip
\noindent\emph{Step 2. Curvature near $y=0$.}
Let $m$ be as in Lemma~\ref{lem:graph}(a). By symmetry and by the Sturmian theorem, $y_s\ne 0$ wherever $|y|<m$.
Lemma~\ref{lem:graph}(b) with $\xi=y$ and $R=m$ gives a uniform curvature
bound on $|y|\le m/2$.

\smallskip
\noindent\emph{Step 3. Covering the curve.}
Choose $0<r<x_T$ so close to $x_T$ that $C(x_T-r)<m^2/4$, where $C$ is
as in \eqref{eq:width}. For $t$ sufficiently close to $T$, if $|x|\ge r$,
then \eqref{eq:width} gives
\[
 y^2\le C\bigl(x_{\max}(t)-r\bigr)<m^2/4.
\]
Thus $|y|<m/2$.
Thus Steps~1 and~2 give a uniform curvature bound on the entire curve
near $T$. By the continuation theorem of Altschuler and Grayson
\cite[Theorem~1.13]{AG}, the flow extends smoothly past $T$, a contradiction.

We conclude that $x_{\max}(t)\to0$. By \eqref{eq:width},
$\max_{\Sone}|\gamma|^2\le x_{\max}(t)^2+C x_{\max}(t)\to0$.\hfill$\square$

\section{Embedded Type II singularities}\label{sec:main}

We now prove Theorem~\ref{thm:main}. Fix $\eps>0$. For $0\le b\le1$,
let $\gamma_b=(x_b,y_b,z_b)$ be the CSF starting from $X_{\eps,b}$
and let $T_b$ be its first singular time. By Theorem~\ref{thm:ext}
with $g(x)=\eps(x^2-b)$ and $c=\eps$, each $\gamma_b$ shrinks to the
origin as $t\uparrow T_b$.

\subsection{Choice of the parameter}
We define two sets
\[
 U_\pm=\{b\in[0,1]:\ \pm z_b(u,t)>0\text{ for all }0<u<\pi
                  \text{ at some }t\in[0,T_b)\}.
\]
\begin{lemma}
    The sets $U_+,U_-$ are disjoint and relatively open in $[0,1]$.
\end{lemma}
\begin{proof}
By the maximum principle, if $z_b(u,t_0)>0$ for all $0<u<\pi$ at some $t_0\in[0,T_b)$, then $z_b(u,t)>0$ for all $0<u<\pi$ and $t>t_0$ because $z_b(u,t)$ vanishes at $u=0,\pi$. Hence $U_+$ and $U_-$ are disjoint.

It remains to show $U_+$ is relatively open in $[0,1]$. The proof for $U_-$ is the same.

If $b\in U_+$, then there exists $t_0<T_b$ such that
\[
 z_b(u,t_0)>0\qquad\text{for }0<u<\pi.
\]
Choose $t_1\in(t_0,T_b)$, by the maximum principle, $z_b(\cdot,t_1)>0$
on $(0,\pi)$. Moreover, one has
\[
 \partial_u z_b(0,t_1)>0,\qquad \partial_u z_b(\pi,t_1)<0.
\]
Thus, for some small $\delta>0$,
 \begin{equation}
 \label{eq:3 inequalities}
  \partial_u z_b(\cdot,t_1)>0 \text{ on }[0,\delta],\quad
  z_b(\cdot,t_1)>0 \text{ on }[\delta,\pi-\delta],\quad
  \partial_u z_b(\cdot,t_1)<0 \text{ on }[\pi-\delta,\pi].
 \end{equation}
By smooth dependence on the initial curve, for $\tilde b$ sufficiently
close to $b$, we have \mbox{$T_{\tilde b}>t_1$}~and
\[
 z_{\tilde b}(\cdot,t_1)\longrightarrow z_b(\cdot,t_1)
 \quad\text{in }C^1([0,\pi])
 \quad\text{as }\tilde b\to b.
\]
Hence the above three inequalities \eqref{eq:3 inequalities} remain valid with $b$ replaced by sufficiently close $\tilde b$. Based on
\(
 z_{\tilde b}(0,t_1)=z_{\tilde b}(\pi,t_1)=0,
\)
one has \[z_{\tilde b}(\cdot,t_1)>0\] on $(0,\pi)$.
Thus $\tilde b\in U_+$, proving the lemma. 
\end{proof}
We are now ready to choose the parameter.

For $b=0$, $z_0(u,0)=\eps\sin u\cos^2u$ is nonnegative and nontrivial
on $(0,\pi)$. For $b=1$, $z_1(u,0)=-\eps\sin^3u$ is negative
on $(0,\pi)$. Thus $0\in U_+$ by the strong maximum principle and
$1\in U_-$. By connectedness of $[0,1]$, there exists
\[
 b_*\in[0,1]\setminus(U_+\cup U_-)\subset(0,1).
\]

We now describe properties of the CSF $\gamma_{b_*}$.

For simplicity of notation, we write $\gamma=\gamma_{b_*}=(x,y,z)$ and $T=T_{b_*}$. We say a scalar function \emph{takes both signs} if it is strictly positive at some point and strictly negative at some other point.

Since $z(u,0)=\eps\sin u(\cos^2u-b_*)$ has exactly six zeros, applying
\cite[Lemma~5.2]{sun2024curve} to the plane $\{z=0\}$ gives
\begin{equation}\label{eq:six}
 \#\{u\in\Sone:z(u,t)=0\}\le6\qquad\text{for }0\le t<T.
\end{equation}
In particular, $z$ has finitely many zeros on $(0,\pi)$ at any
regular time. 

If $z$ had a weak sign on $(0,\pi)$ at some time, the strong maximum
principle would give a strict sign at a later time, contrary to the
choice of $b_*$. 

Thus
\begin{equation}\label{eq:both whole interval}
 z(\cdot,t)\text{ takes both signs on }(0,\pi)
 \quad\text{for every }0\le t<T.
\end{equation}

By symmetry, one has $z(\pi-u,t)=z(u,t)$, thus
\begin{equation}\label{eq:both}
 z(\cdot,t)\text{ takes both signs on }(0,\pi/2)
 \quad\text{for every }0\le t<T.
\end{equation}

\subsection{Embeddedness}

By Lemma~\ref{lem:xgraphs} and symmetry, $\gamma$ is embedded if and only if $z(\pi/2,t)$ is nonzero.

By \eqref{eq:both} and symmetry, $z$ has at least one zero on each of the interval $(0,\pi/2)$, $(\pi/2,\pi)$, $(\pi,3\pi/2)$ and $(3\pi/2,2\pi)$. Together with the two tips these account for all six
zeros allowed by \eqref{eq:six}. 

Thus $z(\pi/2,t)\ne0$ for all $0\le t<T$ and $\gamma$ is embedded.

\subsection{Exclusion of Type I singularities}
We denote by $P_{xz}$ the projection onto the $xz$-plane.

We first show that the projected curve $P_{xz}(\gamma)$ has an inflection point (curvature vanishes)
at every regular time. Fix $t<T$. By \eqref{eq:signs}, for $u\in(0,\pi)$, the projected curve can be written as a graph
\[
 z=f(x),\qquad -x_{\max}(t)<x<x_{\max}(t).
\]
Since the two tips lie on the $x$-axis, $f$ extends continuously to
the endpoints with $f(-x_{\max}(t))=f(x_{\max}(t))=0$. By \eqref{eq:both}, $f$
takes both signs. Hence $f$ can be neither convex nor concave.
Thus $f_{xx}$ vanishes somewhere in $(-x_{\max}(t),x_{\max}(t))$,
and so does the curvature $|f_{xx}|/(1+f_x^2)^{3/2}$ of the graph.

Suppose now that the singularity is of Type~I. Since $\gamma$ shrinks
to the origin, by \cite[Proposition~2.3, (a)$\Rightarrow$(b)]{sun2025singularities}
there exists a sequence $t_j\uparrow T$ such that, up to
reparametrization,
\[
 \Gamma_j:=\frac{\gamma(\cdot,t_j)}{\sqrt{2(T-t_j)}}
 \longrightarrow\Gamma
\]
smoothly, where $\Gamma$ is a closed planar shrinker, possibly multiply
covered. By the classification of Abresch and Langer
\cite[Theorem~A]{AL}, the curvature of $\Gamma$ is everywhere positive.
In particular, $\Gamma$ does not pass through the origin, since the
shrinker equation gives $\Gamma_{\sigma\sigma}=-\Gamma^\perp$, where
$\sigma$ denotes arclength and $\Gamma^\perp$ is the normal component
of the position vector.

We claim that $\Gamma$ lies in the $xz$-plane. Indeed, by
symmetry, the two tips of $\Gamma_j$ are opposite points on
the $x$-axis and the two midpoints are opposite points on the
$z$-axis. Passing to a subsequence, these four points converge to
two pairs of nonzero opposite points on $\Gamma$. They span the
$xz$-plane, proving the claim.

Thus the $xz$-projections of $\Gamma_j$ converge in $C^2$ to $\Gamma$
itself. Since $\Gamma$ is a closed immersion with positive curvature,
these projections are immersed and have positive curvature for all
sufficiently large $j$. On the other hand, each of them is a dilation
of the $xz$-projection of $\gamma(\cdot,t_j)$ and therefore has a point
of zero curvature. This contradiction proves that the singularity is
of Type~II.

\subsection{Total curvature}\label{subsec:total-curvature}
Recall that we denote by $\Ptot(X_{\eps,b})$ the total curvature. In this subsection, we show that $\Ptot(X_{\eps,b})=2\pi+O(\eps)$ as $\eps\downarrow0$, uniformly for $0\le b\le1$. 

Put $X=X_{\eps,b}$ and $B=\sqrt{1+(1-b)^2}$.
Differentiating with respect to $u$, we obtain
\[
 \begin{aligned}
 X'&=\bigl(-\sin u,\eps(1-2\sin^2u),\eps(1-b-3\sin^2u)\cos u\bigr),\\
 X''&=\bigl(-\cos u,-4\eps\sin u\cos u,-\eps(7-b-9\sin^2u)\sin u\bigr).
 \end{aligned}
\]
Thus
\[
 \begin{aligned}
 X'\times X''
 &=\eps\begin{pmatrix}
  \eps\sin u\bigl[4(1-b-3\sin^2u)\cos^2u-(1-2\sin^2u)(7-b-9\sin^2u)\bigr]\\
  -(1-b-3\sin^2u)\cos^2u-(7-b-9\sin^2u)\sin^2u\\
  4\sin^2u\cos u+(1-2\sin^2u)\cos u
 \end{pmatrix}\\
 &=\eps\bigl(O(\eps|\sin u|),b-1-3\sin^2u+6\sin^4u,(1+2\sin^2u)\cos u\bigr).
 \end{aligned}
\]
We define $D=\sin^2u+\eps^2 B^2$.

Since $\cos^2u=1-\sin^2u$ and $1\le B\le\sqrt2$, we have, uniformly in $u$ and $b$,
\[
 |X'|^2=D+O(\eps^2\sin^2u)=D(1+O(\eps^2)),\qquad
 \frac{\left|X^{\prime} \times X^{\prime \prime}\right|^2}{\varepsilon^2}=B^2+O\left(\sin ^2 u\right).
\]
Thus, 
\[
\left|\frac{\left|X^{\prime} \times X^{\prime \prime}\right|}{\varepsilon}-B\right|=\frac{O\left(\sin ^2 u\right)}{\left|X^{\prime} \times X^{\prime \prime}\right| / \varepsilon+B}=O\left(\sin ^2 u\right)
\]
and $|X'\times X''|=\eps B+O(\eps\sin^2u)$.

It follows that
\[
 \frac{|X'\times X''|}{|X'|^2}
 =\frac{\varepsilon B+O\left(\varepsilon \sin ^2 u\right)}{D\left(1+O\left(\varepsilon^2\right)\right)}
 =\frac{\eps B}{D}+O\left(\frac{\eps(\sin^2u+\eps^2)}{D}\right)
 =\frac{\eps B}{D}+O(\eps),
\]
where the last inequality is because $D\ge\sin^2u+\eps^2$.

Integrating over $[0,2\pi]$ and setting $v=\tan u$ on $[0,\pi/2)$ gives 
\[
 \Ptot(X_{\eps,b})
 =4\eps B\int_0^\infty\frac{dv}{\eps^2B^2+(1+\eps^2B^2)v^2}+O(\eps)
 =\frac{2\pi}{\sqrt{1+\eps^2 B^2}}+O(\eps)
 =2\pi+O(\eps).
 \tag*{$\square$}
\]

\subsection*{Use of AI}
The example was found by ChatGPT. The author has checked, simplified and rewritten the paper. The author takes full responsibility for the correctness of the argument.

\end{document}